\documentclass[10pt,a4paper,reqno]{amsart}
\usepackage[utf8]{inputenc}
\usepackage{amsmath,pdfsync,verbatim,graphicx,epstopdf,enumerate,latexsym,amssymb,mathtools,thmtools,thm-restate,accents,cancel,amsthm}
\usepackage[usenames]{color}
\usepackage[abbrev,nobysame]{amsrefs}
\mathtoolsset{showonlyrefs} 
\usepackage[colorlinks=true]{hyperref}
\hypersetup{allcolors=blue}
\usepackage[framemethod=tikz]{mdframed}
\usepackage{tikz}
\usepackage[normalem]{ulem}
\usetikzlibrary{calc,trees,positioning,arrows,chains,shapes.geometric,decorations.pathreplacing,decorations.pathmorphing,shapes,matrix,shapes.symbols}
\usepackage{amsthm}
\newtheorem{theorem}{Theorem}

\newtheorem{proposition}{Proposition}[section]
\newtheorem{remark}{Remark}[section]
\newtheorem{definition}{Definition}[section]
\numberwithin{equation}{section}

\newcommand{\R}{\mathbb{R}}
\newcommand{\D}{\mathrm{d}}

\newcommand{\om}{\omega}

\newcommand{\Cb}{\mathbb{C}}

\newcounter{assump}

\renewcommand{\S}{\mathbb{S}}

\newcommand{\PD}{\partial}

\usepackage[normalem]{ulem}

\title[Semilinear bi-wave equation]{A Direct and Inverse Problem for the semi-linear bi-wave equation with two wave-speeds}

\begin{document}
\begin{abstract}
In this article we solve a forward and an inverse problem for a semilinear bi-wave partial differential equation (PDE) with two wave speeds. For the forward problem, we prove well-posedness of the PDE for a class of initial and boundary data. For the inverse problem, we prove that the boundary input-output map uniquely determines the nonlinear perturbations of the mentioned PDE up to order three. We use higher order linearization to convert the problem to a series of inverse problems for the linear bi-wave operator and use the recently developed \emph{Momentum Light Ray Transform (MLRT)} techniques to conclude the uniqueness of the coefficients.
\end{abstract}



\author{Sombuddha Bhattacharyya}
\address{Department of Mathematics, Indian Institute of Science Education and Research, Bhopal, India.}
\email{sombuddha@iiserb.ac.in}

\author{Pranav Kumar}
  \address {Yau Mathematical Sciences Center, Tsinghua University, Beijing, China.}
\email{kumarp@tsinghua.edu.cn}

\author{Tuhin Mondal}
\address{Department of Mathematics, Indian Institute of Science Education and Research, Bhopal, India.}
\email{tuhin22@iiserb.ac.in}

\maketitle

\section{Introduction and main results}
Let $\Omega \subset \mathbb{R}^{n}, n\geq 2,$ be a bounded domain with smooth boundary $\partial \Omega$. For $T>0$, let $Q:=(0,T)\times \Omega$ and denote its lateral boundary by $\Sigma:=(0,T)\times \partial\Omega$. We consider a semi-linear bi‑wave partial differential operator 
$\mathcal{L}_{A}$ defined as 
\begin{equation}\label{Operator}
\mathcal{L}_{A}u \coloneq (\Box_{c_1}\circ \Box_{c_2})u+\sum_{j=0}^{3}\sum_{i_1 ,\dots ,i_j=0}^{n}A^{(j)}_{i_1 \dots i_j}((t,x),u)D^{j}_{i_1 \dots i_j}u,
\end{equation}
where 
\[
\Box_{c_1}\circ \Box_{c_2} := (\partial_{t}^{2} - c_1^2 \Delta_{x})\circ(\partial_t^{2} - c_{2}^2 \Delta_x),
\]
is the bi-wave operator with constant wave speeds $c_1, c_2 > 0$. For each $j=0,1,2,3$, the coefficient $A^{(j)}((t,x),z)$ is a symmetric $j$-tensor fields on $Q$, smooth and compactly supported in $(t,x) \in Q$ and holomorphic in $z\in \mathbb{C}$. We set
\[  D^{j}_{k_1 \dots k_j} = \frac{1}{\mathrm{i}^j}\frac{\partial^{j}}{\partial_{k_1}\dots \partial_{k_j}},
\quad \mbox{where } k_1 ,\dots , k_j \in \{0,1,\dots,n\},
\] 
with the convention that $\mathrm{i}=\sqrt{-1}$,
$\partial_0=\partial_t,\,\partial_j=\partial_{x_j}\text{ for }1\leq j\leq n$.
For $j=0$, we use the convention $D^0u=u$. 

We denote by $S^j$ the space of symmetric $j$-tensor fields on $\R^{1+n}$ with the convention $S^0=\mathbb{C}$. For $j=0,1,2,3$, we assume that the coefficients $A^{(j)}: Q \times \mathbb{C} \to S^j$ satisfy the following assumptions:
\begin{enumerate}
    \item\label{Asmp_1} The map $\mathbb{C} \ni z \mapsto A^{(j)}(\cdot, z)$ is holomorphic with values in $C_c^{\infty}(Q; S^j)$.
    \item\label{Asmp_2} $A^{(j)}((t,x),0)=0$ for all $(t,x)\in Q$ and $j=0,1,2,3$.
\end{enumerate}
We consider the following initial boundary value problem (IBVP):
\begin{equation}\label{IBVP_Non-lin_biwave}
    \begin{aligned}
\begin{cases}
\mathcal{L}_{A}u(t,x)=0&\text {in } Q,\\
\partial_t^\alpha u(0,x)=\psi_{(\alpha)}(x),
\quad \alpha=0,1,2,3,
&\text{in }\Omega,\\
(u(t,x),\Box_{c_2}u(t,x))=(f(t,x),g(t,x))
&\text{on }\Sigma,
\end{cases}
    \end{aligned}
\end{equation}
where $\psi_{(\alpha)},$ $\alpha=0,1,2,3$, denote the initial data, and $f$ and $g$ denote the boundary data.

In this article, we study the direct and inverse problems associated with the semilinear bi-wave operator defined in \eqref{Operator}. In Theorem ~\ref{Wellposedness-thm}, we prove that the IBVP \eqref{IBVP_Non-lin_biwave} admits a unique solution for sufficiently small initial and boundary data. We now define the input-output map associated to the operator $\mathcal{L}_A$ as follows:
\begin{equation}\label{Input_output_Op}
\begin{aligned}
\Lambda_{A}:U_\delta
&\to H^{m+1}(\Sigma)\times H^m(\Sigma)
\times\prod_{\alpha=0}^{3}H^{m+2-\alpha}(\Omega),\\
(\psi_{(0)},\psi_{(1)},\psi_{(2)},\psi_{(3)},f,g)
&\mapsto
\bigl(
\PD_\nu u|_\Sigma,\,
\PD_\nu(\Box_{c_2}u)|_\Sigma,\,
u|_{t=T},\,
\PD_tu|_{t=T},\,
\PD_t^2u|_{t=T},\,
\PD_t^3u|_{t=T}
\bigr),
\end{aligned}
\end{equation}
where $\nu$ denotes the outward unit normal to $\partial\Omega$, $U_\delta$ is defined in \eqref{U_delta} and $u$ denotes the unique solution to \eqref{IBVP_Non-lin_biwave}.
The inverse problem we prove here is to determine the lower order tensorial perturbations ($A^{(j)}$s) from the input-output map $\Lambda_A$.

We now state the inverse problem here.

\begin{theorem}\label{Main-thm1}
Let $Q=(0,T)\times\Omega$, where $T>0$ and $\Omega\subset\R^n$, $n\geq2$, is a bounded domain with smooth boundary. Let $A^{(j)}$ and $\widetilde A^{(j)}$, $j=0,1,2,3$, satisfy assumptions \ref{Asmp_1}--\ref{Asmp_2}, such that the IBVP \eqref{IBVP_Non-lin_biwave} is well-posed with the perturbations $A^{(j)}$ and $\widetilde A^{(j)}$. If $\Lambda_{A}=\Lambda_{\widetilde{A}}$ on $U_{\delta}$, then 
$$A^{(j)}=\widetilde A^{(j)}, \qquad \text { in } Q\times\mathbb C, \quad \text{for} \quad j=0,1,2,3.$$
\end{theorem}

The proof of Theorem~\ref{Main-thm1} relies on higher-order linearization of the input-output map and the following density result for solutions of the linear bi-wave equation.

\begin{theorem}\label{Main-thm2}
Let $Q=(0,T)\times\Omega$, where $T>0$ and $\Omega\subset\R^n$, $n\geq2$, is a bounded domain with smooth boundary. Let $F^{(j)}\in C_c^\infty(Q; S^j)$, $j=0,1,2,3$. Suppose that
\begin{equation}\label{maineq2}
\begin{aligned}
&\sum_{j=0}^{3}\sum_{i_1,\ldots,i_j=0}^{n}
\int_Q F_{i_1\cdots i_j}^{(j)}
\left(
v^{(1)}D_{i_1\cdots i_j}^{j}v^{(2)}
+v^{(2)}D_{i_1\cdots i_j}^{j}v^{(1)}
\right)v^{(0)}\,\mathrm{d}t\,\mathrm{d}x=0
\end{aligned}
\end{equation}
for all $v^{(l)}$, $l=0,1,2$, satisfying
\begin{equation}\label{biwave}
(\Box_{c_1}\circ\Box_{c_2})v^{(l)}=0\quad\text{in }Q.
\end{equation}
Then $F^{(j)}=0$ in $Q$ for $j=0,1,2,3$.
\end{theorem}

\begin{remark}
    The smoothness assumption on $\partial\Omega$ allows us to invoke the regularity results for the wave equation (see \cite[Theorem~2.45]{Lassas_Book}). However, this assumption can be dropped in Theorem~\ref{Main-thm2} by extending the tensor fields by zero to a larger ball.
\end{remark} 

Bi-wave-type operators arise in simplified Ginzburg--Landau models for $d$-wave superconductivity; see \cites{PhysRevB.53.12481,Qiang-d-wave,Xiaobing-Michael-1}. Uniqueness and conditional stability results for a Cauchy problem associated with the product of two wave operators with third-order perturbation were established in \cite{Isakov_biwave} using Carleman estimates. In the context of inverse problems, the question of uniquely determining two spatially dependent coefficients $c_{1}$ and $c_{2}$ in the fourth-order hyperbolic equation
\[
(c_{1}(x)\partial_t^2-\partial_x^2)
(c_{2}(x)\partial_t^2-\partial_x^2)u=0,
\]
from lateral boundary measurements was raised in \cite[Chapter 8, Problem 8.1]{IsakovBook}. A stability result for the recovery of lower-order matrix-valued coefficients in a one-dimensional hyperbolic system with two distinct wave speeds was established in \cite{RakeshSacks}. To the best of our knowledge, the general uniqueness problem remains open. More recently, the direct and inverse problems for the bi-wave operator with $c_1=1=c_2$ and time-dependent perturbations up to order two were studied in \cite{BK2026}, where uniqueness was established from partial boundary measurements. To the best of the author's knowledge, this is the first work on inverse problem for bi-wave operator with two independent wave-speeds.

Inverse problems for nonlinear hyperbolic equations have received considerable attention in recent years. The pioneering work \cite{KLU2018} established fundamental results for inverse problems associated with semilinear wave equations on Lorentzian manifolds. Subsequently, inverse problems for semilinear and quasilinear wave equations have been investigated in several works; see \cites{FLO2021,FO2022,HUZ2022} and the references therein. The recovery of general nonlinear terms in semilinear hyperbolic equations from boundary measurements was studied in \cite{Kian2021}. Uniqueness, reconstruction and stability results for inverse problems associated with semilinear wave equations were obtained in \cite{LLPT2022,LLPT25}. We refer to \cite{LW2025} for a partial data uniqueness result for semilinear wave equations on Lorentzian manifolds. We refer to \cite{AUZ21,UZ22,LiZhang2024,LiZhang2025,FYY23,UZ24} for related inverse problems arising in nonlinear acoustics and elasticity. Inverse problems for hyperbolic equations involving unknown sources and nonlinearities have also been investigated. The simultaneous determination of unknown sources and nonlinear terms in a hyperbolic system was studied in \cite{LLL2024}. We also refer to \cite{KLU2018,FLO2021} for related inverse problems involving source-to-solution maps. More recently, the recovery of the source term and coefficients in a semilinear wave equation, up to a natural gauge symmetry, was established in \cite{LLPT2025}.

The novelty of this article lies in establishing a density result for solutions of linear bi-wave equation with two independent wave speeds, which enables us to determine tensorial perturbations up to order three. Coupling the density result with the method of higher-order linearizations, we prove Theorem \ref{Main-thm1}. The proof of the density result is based on suitable construction of solutions of the bi-wave equation and recently established characterization of the kernel of the momentum light ray transform (MLRT) on symmetric tensor fields. We make use of the structure of the bi-wave operator and its solutions to generate multiple MLTRs of the higher order tensorial components. Though MLTR of higher order tensors are not always uniquely invertible (see Theorem \cite[Theorem ~2]{bhattacharyya_Tuhin_Suman2025}), we use a recursive construction of solutions of the linear bi-wave equation to overcome this difficulty. For the direct problem in Theorem \ref{Wellposedness-thm}, we establish existence, uniqueness and stability of the nonlinear IBVP \eqref{IBVP_Non-lin_biwave} under a structural assumption on the third-order nonlinear perturbation. We emphasize that the assumption is sufficient but not necessary for Theorem \ref{Main-thm1} and not required for the density result in Theorem \ref{Main-thm2}.

 Our linearization techniques in this article is motivated from the inverse boundary value problems for semilinear and quasilinear elliptic equations, which have been studied extensively. We refer to \cites{ABK2026,BKSU2023,Katya-Uhlmann-gradient-nonlinearities,LLLS2021,LLLS2021Partial,Kian-katya-Uhlmann_quasilinear_conductivity,KUY_complex24,lai2020partial,MU20,LLST_Fractional_22,LL23,Salo_Tzou23} and the references therein for recent developments in inverse problems for nonlinear elliptic equations.

\noindent
The article is organized as follows. In Section~\ref{Sec_2}, we collect some preliminary results on symmetric tensor fields, light ray transforms and momentum light ray transforms, and construct geometric optics solutions for the bi-wave equation. Section~\ref{Sec_3} is devoted to the well-posedness of the forward problem, i.e. Theorem \ref{Wellposedness-thm}. The proof of Theorem~\ref{Main-thm2} is given in Section~\ref{Sec_4}, while Section~\ref{Sec_5} contains the proof of Theorem~\ref{Main-thm1}.

\section{Preliminaries}\label{Sec_2}
In this section, we recall the basic definitions and properties of symmetric tensor fields, the light ray transform (LRT), and the momentum light ray transform (MLRT). We then construct geometric optics solutions to the bi-wave equation.
\subsection{Definitions and notation}
We introduce some necessary definitions and notation used throughout this article. We follow the notation and definitions from Sharafutdinov's book \emph{Integral Geometry of Tensor Fields} \cite{Sharafutdinov_book}. 

Let $m\geq 0$, $n\geq 2$. We denote by $T^{m}=T^{m}(\R^{1+n})$ the complex vector space of $\R$-multilinear functions from $\underbrace{\R^{1+n}\times \cdots \times \R^{1+n}}_\text{m-times}$ to $\mathbb{C}$. Let $\{e_{0}, \cdots, e_{n-1}, e_{n}\}$ be the standard basis for $\R^{1+n}$. We write the components of the tensor $f^{(m)} \in T^{m}$ as 
\[
f^{(m)}_{i_{1}\cdots i_{m}} := f^{(m)}(e_{i_{1}},\cdots,e_{i_{m}}), \text{ for } i_1,\dots,i_m\in\{0,1,\dots,n\}.
\]
For $f^{(m)}\in T^{m}$, $g^{(k)}\in T^{k}$, their tensor product $f^{(m)}\otimes g^{(k)}\in T^{m+k}$ is defined by 
\[
f^{(m)}\otimes g^{(k)}(x_{1}, \cdots, x_{m+k})=f^{(m)}(x_{1},\cdots, x_{m})g^{(k)}(x_{m+1},\cdots, x_{m+k}).
\]
Let $S^m\subset T^m$ be the space of all symmetric $m$-tensors. Let $\sigma: T^{m}\to S^{m}$ denote the symmetrization operator, given as,
\[
     \sigma f^{(m)}(x_{1}, \cdots, x_{m})=\frac{1}{m!}\sum_{\pi\in \Pi_{m}}f^{(m)}(x_{\pi(1)}, \cdots,  x_{\pi(m)}),
 \]
where $\Pi_{m}$ is the set of all permutations of the set $\{1,\cdots, m\}$.
The symmetrized tensor product is defined by 
\[
(f^{(m)}\odot g^{(k)})(x_{1}, \cdots x_{m+k})
:=\sigma(f^{(m)} \otimes g^{(k)})(x_{1}, \cdots x_{m+k}).
\]
For any $g^{(2)}\in S^{2}$, we define the operator $i_{g^{(2)}}:S^m\to S^{m+2}$ 
by
\[
i_{g^{(2)}}f^{(m)}
:=g^{(2)}\odot f^{(m)}, \quad \mbox{i.e.}\quad 
(i_{g^{(2)}}f^{(m)})_{i_{1}\cdots i_{m+2}}
:= (g^{(2)} \odot f^{(m)})_{i_{1}\cdots i_{m+2}}.
\]
We denote the Minkowski metric tensor (with speed $c>0$) by 
\[
g_c = \mathrm{diag}(-c^2,1,\dots,1).
\]
Then the operator $i_{g_c}$ has the following component-wise representation:
\begin{equation}
(i_{g_c} f^{(m)})_{i_1\dots i_{m+2}}=\frac{1}{(m+2)!}\sum_{\pi \in \Pi_{m+2}}f^{(m)}_{i_{\pi(1)}\dots i_{\pi(m)}}\  (g_c )_{i_{\pi(m+1)}i_{\pi(m+2)}},
\end{equation}
where $\Pi_{m+2}$ is the set of all permutations of the set $\{1,\dots,m+2\}$.
For $Q\subset\mathbb{R}^{1+n}$, we denote $C_c^\infty(Q;S^m)$ to be the space of all smooth and compactly supported symmetric $m$-tensor fields on $Q$.

\subsection{Momentum light ray transform}
We begin by recalling the definition of the light ray transform (LRT), following \cite{Ali_Joonas_lauri_LRT_2021}.

\begin{definition}
Let $m\in\mathbb{N}\cup\{0\}$ and $n\geq2$. The light ray transform (LRT) is the linear map 
\[
L_c^{m}:C_c^{\infty}(\R^{1+n};S^m)\to C^{\infty}(\R^{1+n}\times \mathbb{S}^{n-1}),
\]
defined for $f^{(m)}\in C_c^\infty(\mathbb{R}^{1+n};S^m)$, by
\[
L_c^m f^{(m)}((t,x),\omega)
=
\sum_{i_1,\dots,i_m=0}^{n}
\widetilde\omega_{i_1}\cdots\widetilde\omega_{i_m}
\int_{\mathbb R}
f^{(m)}_{i_1\dots i_m}
\big((t,x)+s\widetilde\omega\big)\,ds,
\]
where $(t,x)\in\mathbb{R}^{1+n},
\omega\in\mathbb{S}^{n-1},
\widetilde\omega=(c,\omega)$, $c>0$.
\end{definition}
The light ray transform has been studied for functions in \cites{Stefanov89,Ramm-Sjostrand91} and for vector fields in \cites{RabieniaHaratbar2018,Krishnan_Vashisth_2020,Plamen-Yang2018}. In contrast, injectivity results for higher-order symmetric tensor fields remain comparatively less developed, although some progress has been made; see \cites{Krishnan_Senapati_Vashisth_2020, LOSU2018, bhattacharyya_Tuhin_Suman2025} and the references therein.

We now recall the definition of the momentum light ray transform (MLRT), following \cite{bhattacharyya_Tuhin_Suman2025}.
\begin{definition}
Let $m,k\in \mathbb{N}\cup\{0\}$ and $n\geq 2$. The $k$-th order MLRT of a symmetric $m$-tensor field $f^{(m)}\in C_{c}^{\infty}(\mathbb{R}^{1+n};S^m)$ is the linear map
\[
L_c^{m,k}:
C_{c}^{\infty}(\mathbb{R}^{1+n};S^m)
\longrightarrow
C^{\infty}(\mathbb{R}^{1+n}\times\mathbb{S}^{n-1}),
\]
defined as
\begin{equation}\label{Def_mlrt}
L_c^{m,k}f^{(m)}((t,x),\omega)
\coloneqq
\sum_{i_{1},\dots,i_{m}=0}^{n}
\widetilde{\omega}_{i_{1}}\cdots\widetilde{\omega}_{i_{m}}
\int_{\mathbb{R}}
s^k f_{i_{1}\dots i_{m}}^{(m)}
((t,x)+s\widetilde{\omega})\,\D s,
\end{equation}
where $(t,x)\in \R^{1+n}$, $\omega\in \mathbb{S}^{n-1}$, and
$\widetilde{\omega}=(c,\omega)$, $c>0$.
\end{definition}
We now recall the following characterization of the kernel of the MLRT from \cite{bhattacharyya_Tuhin_Suman2025}, which will be used in the proof of Theorem \ref{Main-thm2}. 

\begin{proposition}\label{thm_fullsph}
    Let $n\geq 2$, $m\in \mathbb{N}\cup \{0\}$, and
    $f^{(m)}\in C_c^\infty(\mathbb{R}^{1+n};S^m)$. Suppose that
    \[
    L_c^{m,m}f^{(m)}((t,x),\omega)=0, \text{ for all }(t,x)\in\mathbb{R}^{1+n},\,\text{and }\omega\in\mathbb{S}^{n-1}.
    \]
    Then
    \begin{equation*}
        f^{(m)}=
        \begin{cases}
            i_{g_{1/c}}f^{(m-2)}, & m\geq 2,\\
            0, & m=0,1,
       \end{cases}
   \end{equation*}
   for some $f^{(m-2)}\in
   C_c^\infty(\mathbb{R}^{1+n};S^{m-2}).$
\end{proposition}

\subsection{Geometric optics solutions for the bi-wave equation}
We present some particular solutions to the bi-wave equation \eqref{biwave}. These solutions will be used in the proof of Theorem ~\ref{Main-thm2}. We first observe that any polynomial of degree at most three satisfies \eqref{biwave}. In particular,

\[
\left[(t,x)\cdot\left(\frac{1}{c_2},-\omega\right)\right]^k,
\qquad k=0,1,2,3,
\]
is a solution of \eqref{biwave}. We also note that 
\[
e^{\pm\frac{\phi}{h}},
\quad \mbox{ where }
\phi(t,x)=(t,x)\cdot(c_j,\omega), \quad \omega\in \mathbb{S}^{n-1}, \quad j=1,2,
\]
satisfy ~\eqref{biwave}. 

We next construct geometric optics solutions for \eqref{biwave}. Since any
solution of $\Box_{c}u=0$, with $c\in\{c_1,c_2\}$, also satisfies \eqref{biwave}, by adapting the construction in \cite{Krishnan_Vashisth_2020} to $\Box_{c}$, we obtain the following result.

\begin{proposition}\label{Prop-GO}
Let $c>0$ and $\omega\in\mathbb S^{n-1}$. There exists $h_0>0$ such that, for every $0<h\leq h_0$, there exists
$u\in H^1(Q)$ satisfying
\[
\Box_{c}u=0 \quad \text{in } Q,
\]
of the form
\[
u(t,x)=e^\frac{\phi(t,x)}{h}\bigl(a(t,x)+hr(t,x;h)\bigr),
\]
where
\[
\phi(t,x)=(t,x)\cdot(c,\omega),
\qquad
a(t,x)=e^{-\mathrm{i}(t,x)\cdot\zeta}, \quad \mbox { with } \zeta\perp\left(\frac{1}{c},-\omega\right),
\]
and the remainder $r\in H^1(Q)$ satisfies
\[
\|r\|_{H^1_{\mathrm{scl}}(Q)}\leq M,
\]
where
\[
\|r\|_{H^1_{\mathrm{scl}}(Q)}^2
:=
\|r\|_{L^2(Q)}^2
+
\|h\nabla_{t,x}r\|_{L^2(Q)}^2,
\]
for some constant $M>0$ independent of $h$.
\end{proposition}
\begin{remark}
The above geometric optics construction will be used in the following way. Let $v$ be the above Geometric optics solution of $\Box_{c_2}v=0$, then any solution $u$ of $\Box_{c_1}u = v$ must solve \eqref{biwave}.
\end{remark}

\section{Direct problem}\label{Sec_3}
In this section, we establish the well-posedness of the
IBVP \eqref{IBVP_Non-lin_biwave} for sufficiently small initial and boundary data. To this end, we first discuss the compatibility conditions and introduce suitable function spaces for the initial and boundary data.
\subsection{Energy spaces and compatibility conditions}
 Let us start by recalling the definition of energy space. For a non-negative integer $m$, define
\begin{equation}\label{energy_sp}
\begin{aligned}
E^m
&=
\bigcap_{k=0}^{m}
C^k\bigl([0,T]; H^{m-k}(\Omega)\bigr),\\
\|u\|_{E^m}
&=
\sup_{0 \le t \le T}
\sum_{k=0}^{m}
\left\|
\partial_t^k u(t,-)
\right\|_{H^{m-k}(\Omega)}.
\end{aligned}
\end{equation}
For $m>n/2$, the space $E^m$ is a Banach algebra with respect to the norm $\|\cdot\|_{E^m}$ (see \cite[p.~595]{choquet2009general}).
More precisely, there exists a constant $C_m>0$ such that
\[
\|uv\|_{E^m}
\leq
C_m \|u\|_{E^m}\|v\|_{E^m},
\,
\forall\, u,v \in E^m.
\]
Define 
\[
B^m(\Omega)\coloneq \prod_{\alpha=0}^3 H^{m+3-\alpha}(\Omega).
\]
Let us recall the compatibility conditions of the following IBVP
 \begin{equation}
\begin{cases}
\Box_cu=p&\text{in }Q,\\
\partial_t^{\alpha}u|_{t=0}=\psi_{(\alpha)}&\text{in }\Omega,\,\text{ for }\alpha=0,1,\\
u=f&\text{on }\Sigma.
\end{cases}
\end{equation}
The compatibility conditions up to order $m$ are given as follows
\begin{equation}\label{compatibility_cond}
    \left\{\begin{aligned}
        \partial_t^j f|_{t=0}&=u_j|_{\partial\Omega},\qquad j=0,1,\dots,m,\text{ where }\\
         u_0&=\psi_{(0)},\\
         u_1&=\psi_{(1)},\\
         u_{j+2}&=c^2\Delta_x u_j+\partial_t^j p|_{t=0},\qquad j= 0,\dots, m-2.
    \end{aligned}\right.
\end{equation}
We use the following standard well-posedness result for the wave operator $\partial_t^2-\Delta_x$; see \cite[Lemma 3.2]{LLL2024}. In that paper, the authors consider the wave operator with speed $1$, but the result extends to any speed $c>0$.

\begin{proposition}\label{prop:wave}
Let $m\in \mathbb{N}$, $c>0$, $F\in E^m$, $\phi\in H^{m+1}(\Omega)$, $\psi\in H^m(\Omega)$, and $h\in H^{m+1}(\Sigma)$. Suppose that the compatibility conditions \eqref{compatibility_cond} are satisfied. Then the following IBVP
\[
\begin{cases}
\Box_c w=F & \text{in }Q,\\
w(0,\cdot)=\phi,\quad \PD_t w(0,\cdot)=\psi
& \text{in }\Omega,\\
w=h & \text{on }\Sigma
\end{cases}
\]
admits a unique solution $w\in E^{m+1}$ with $\PD_\nu w|_\Sigma\in H^m(\Sigma)$. Moreover,
\begin{equation}\label{eq:waveestimate}
\|w\|_{E^{m+1}}
+\|\PD_\nu w\|_{H^m(\Sigma)}
\leq C\left(
\|F\|_{E^m}
+\|\phi\|_{H^{m+1}(\Omega)}
+\|\psi\|_{H^m(\Omega)}
+\|h\|_{H^{m+1}(\Sigma)}
\right).
\end{equation}
\end{proposition} 

Let us consider the following IBVP
\begin{equation}\label{IBVP_non_trv}
    \left\{ \begin{array}{cc}
     (\Box_{c_1}\circ \Box_{c_2})u=q & \text{ in } Q,\\
     \partial_{t}^{\alpha}u|_{t=0}=\psi_{(\alpha)}& \text{ in } \Omega \times\{0\}, \, \text{ for } \alpha =0,1,2,3,\\(u,\Box_{c_2} u)=(f,g)& \text{ on } \Sigma.
\end{array}
\right.
\end{equation} 
Note that IBVP \eqref{IBVP_non_trv} can be rewritten as the following system
\begin{equation}\label{prothom_tukro}
    \left\{\begin{aligned}
    &\Box_{c_1}p = q && \text{ in } Q,\\
    &\partial_t^{\alpha} p \big|_{t=0}= (\psi_{(2+\alpha)}-c_2^2\Delta_x\psi_{(\alpha)})\coloneqq w_{(\alpha)} && \text{ in } \Omega\times \{0\},\text{ for }\alpha=0,1,\\
    &p = g && \text{ on } \Sigma,
\end{aligned}
\right.
\end{equation}
and, 
\begin{equation}\label{dwitiyo_tukro}
    \left\{\begin{aligned}
    &\Box_{c_2}u = p && \text{ in } Q,\\
    &\partial_t^{\alpha} u\big|_{t=0} = \psi_{(\alpha)} && \text{ in } \Omega\times \{0\},\ \alpha=0,1,\\
    &u= f && \text{ on } \Sigma.
\end{aligned}
\right.
\end{equation}
Now following \eqref{compatibility_cond}, we compute the compatibility conditions of IBVP \eqref{prothom_tukro} up to order $m$, and for $\alpha=0,1$ we get
\begin{equation}\label{CC1}
    \begin{aligned}
        \begin{cases}
            \partial_t^{\alpha}g\Big|_{t=0}
            =\Big\{\psi_{(2+\alpha)}
            -c_2^2\Delta_x\psi_{(\alpha)}\Big\}\Big|_{\partial\Omega},\\
            \partial_t^{2+\alpha}g\Big|_{t=0}
            =\Big[c_1^2\Delta_x
            \Big\{\psi_{(2+\alpha)}
            -c_2^2\Delta_x\psi_{(\alpha)}\Big\}+\partial_t^{\alpha}q|_{t=0}\Big]\Big|_{\partial\Omega},\\
            \partial_t^{4+\alpha}g\Big|_{t=0}
            =\Big[c_1^4\Delta_x^2
            \Big\{\psi_{(2+\alpha)}-c_2^2\Delta_x\psi_{(\alpha)}\Big\}+c_1^2\Delta_x\partial_t^{\alpha}q|_{t=0}+\partial_t^{2+\alpha}q|_{t=0}\Big]\Big|_{\partial\Omega},\\
            \text{ and higher order derivatives of }g \text{ up to order } m.
        \end{cases}
    \end{aligned}
    \end{equation}

Similarly, for IBVP \eqref{dwitiyo_tukro}, $(m+1)$th order compatibility conditions are 
\begin{equation}\label{CC2}
    \begin{aligned}
        \begin{cases}
            \partial_{t}^{\alpha}f\Big|_{t=0}
            =\psi_{(\alpha)}\Big|_{\partial\Omega},
            &\text{for } \alpha=0,1,2,3,\\
            \partial_t^{\alpha +4}f\Big|_{t=0}
            =\Big[\Big\{(c_1^2+c_2^2)\Delta_x\psi_{(2+\alpha)}
            -c_1^2c_2^2\Delta_x^2\psi_{(\alpha)} \Big\}+\partial_t^{\alpha}q|_{t=0}\Big]
            \Big|_{\partial \Omega},
            &\text{for } \alpha=0,1,\\
            \text{ and higher order derivatives of }f \text{ up to order } m+1.
        \end{cases}
    \end{aligned}
\end{equation}
\begin{remark}
    Throughout this section, we assume that the source term $q$ in the IBVP \eqref{IBVP_non_trv} satisfies
    \[
    \partial_t^{l}q|_{t=0}=0, \text{ for } l=0,1,2,\dots,m-2, 
    \]
    where $m$ is the order of the compatibility conditions of the IBVP \eqref{prothom_tukro}.
\end{remark}
Now we define the space of initial and boundary data. For $\delta>0$, define
\begin{equation}\label{U_delta}
\begin{aligned}
U_\delta=\Bigl\{&(\psi_{(0)},\psi_{(1)},\psi_{(2)},\psi_{(3)},f,g)\in B^m(\Omega)\times H^{m+3}(\Sigma)\times H^{m+1}(\Sigma):  \\&\text{ conditions  \eqref{CC1},\, \eqref{CC2} are satisfied, and }\\& \sum_{\alpha=0}^3
\|\psi_{(\alpha)}\|_{H^{m+3-\alpha}(\Omega)}
+\|f\|_{H^{m+3}(\Sigma)}
+\|g\|_{H^{m+1}(\Sigma)}<\delta\Bigr\}.
\end{aligned}
\end{equation}

\subsection{Well-posedness of the forward problem}
We now prove the well-posedness of the IBVP \eqref{IBVP_Non-lin_biwave} for sufficiently small initial and boundary data. The broad idea of the proof is similar to that in \cite{LLLS2021}. However, the structure of the operator $\mathcal{L}$ introduces several technical difficulties, which we deal with in this section.
We define the following Banach spaces for solutions and input output data as
\begin{equation}\label{spaceX}
\begin{aligned}
X_1
&= \Big\{ (\psi_{(0)},\dots, \psi_{(3)},f,g)\in B^m(\Omega)\times H^{m+3}(\Sigma)\times H^{m+1}(\Sigma):\text{ satisfying \eqref{CC1},\, \eqref{CC2}}\Big\},\\
X_2
&=\Big\{
u\in E^{m+2}:\,
(\Box_{c_1}\circ\Box_{c_2})u\in E^m,\,
\Box_{c_2}u\in E^{m+1},\, \partial_{\nu}u|_{\Sigma}\in H^{m+1}(\Sigma),\\&\hspace{2.7cm}
\partial_{\nu}(\Box_{c_2}u)|_{\Sigma}\in H^m(\Sigma),\,\partial_t^\alpha u|_{t=0}\in H^{m+3-\alpha}(\Omega),\ \alpha=0,1,2,3,\\
&\hspace{2.7cm}
u|_{\Sigma}\in H^{m+3}(\Sigma),\,
\Box_{c_2}u|_{\Sigma}\in H^{m+1}(\Sigma),\partial_t^l (\Box_{c_1}\circ\Box_{c_2})u|_{t=0}=0, \\
&\hspace{2.7cm}
\text{ for }l=0,\cdots,m-2, \mbox{ with }\psi_{(\alpha)}=\partial_t^\alpha u|_{t=0}, f=u|_{\Sigma},\, g=\Box_{c_2}u|_{\Sigma} \\&\hspace{2.7cm} 
\mbox{ satisfying } \eqref{CC1}, \eqref{CC2} 
\Big\}, \\
X_3
&=\Big\{q\in E^{m}:\partial_t^{j}q\Big|_{t=0}=0, \text{ for } j=0,1,2, \dots m-2\Big\}\times X_1,
\end{aligned}
\end{equation}
with respect to the following norms respectively
\begin{equation}\label{X_1norm}
\begin{aligned}
\|(\psi_{(0)},\ldots,\psi_{(3)},f,g)\|_{X_1}
&=\sum_{\alpha=0}^3
\|\psi_{(\alpha)}\|_{H^{m+3-\alpha}(\Omega)}
+\|f\|_{H^{m+3}(\Sigma)}
+\|g\|_{H^{m+1}(\Sigma)},
\end{aligned}
\end{equation}
\begin{equation}\label{X_2norm}
    \begin{aligned}
        \|u\|_{X_2}
&=\|u\|_{E^{m+2}}
+\|\Box_{c_2}u\|_{E^{m+1}}
+\|(\Box_{c_1}\circ\Box_{c_2})u\|_{E^m}+\|\partial_{\nu}u|_{\Sigma}\|_{H^{m+1}(\Sigma)}\\&+\|\partial_{\nu}(\Box_{c_2}u)|_{\Sigma}\|_{H^{m}(\Sigma)}+\|(u|_{t=0},\dots,\partial_t^3u|_{t=0},u|_{\Sigma},\Box_{c_2}u|_{\Sigma})\|_{X_1},
    \end{aligned}
\end{equation}
\begin{equation}\label{X_3norm}
\begin{aligned}
\|(p,q)\|_{X_3}
&=\|p\|_{E^m}+\|q\|_{X_1}.
\end{aligned}
\end{equation}

\begin{theorem}\label{Wellposedness-thm}
Let $Q=(0,T)\times\Omega$, where $T>0$ and $\Omega\subset\R^n$, $n\geq2$, is a bounded domain with smooth boundary. Let $m>n/2$ and assume that $A^{(j)}:Q\times\Cb\to S^j$, $j=0,1,2,3$, satisfy assumptions \ref{Asmp_1}--\ref{Asmp_2} and $A^{(3)}=i_{g_{\frac{1}{c_2}}}\Phi^{(1)}$ with $\Phi^{(1)}$ satisfying assumptions \ref{Asmp_1}--\ref{Asmp_2}. Then there exist constants $\delta>0$ and $C>0$ such that, for every $(\psi_{(0)},\psi_{(1)},\psi_{(2)},\psi_{(3)},f,g)\in U_\delta$, the IBVP \eqref{IBVP_Non-lin_biwave} admits a unique solution $u\in X_2$ with $\|u\|_{X_2}<\delta$, satisfying
\[
\|u\|_{E^{m+2}}
\leq C\|(\psi_{(0)},\psi_{(1)},\psi_{(2)},\psi_{(3)},f,g)\|_{X_1}.
\]
Moreover, the solution map
\[
S:U_\delta\to X_2,\qquad
(\psi_{(0)},\psi_{(1)},\psi_{(2)},\psi_{(3)},f,g)\mapsto u,
\]
is holomorphic.
\end{theorem}

\begin{proof}
We utilize the implicit function theorem for a holomorphic map between complex Banach 
spaces (see \cite[p.~144]{Inverse_spectral_theory}). 
Let us consider the following map $F:X_1\times X_2\to X_3$, where 
\[
    F(\psi_{(0)},\dots, \psi_{(3)}, f,g,u)=\left( \mathcal{L}_{A} u, u|_{t=0} - \psi_{(0)}, \dots, \partial_{t}^{3} u|_{t=0} - \psi_{(3)}, u|_{\Sigma} - f,\Box_{c_2} u|_{\Sigma} - g \right).
    \]

\medskip \noindent \emph{Step 1: Well-definedness.} We first verify that the map $F$ is well-defined. By the definition of $X_1$,
\[
(\psi_{(0)},\ldots,\psi_{(3)},f,g)\in X_1 \implies \left\{ \begin{aligned}
    \psi_{(\alpha)}&\in H^{m+3-\alpha}(\Omega),
\,\text{for } \alpha=0,1,2,3,\\
f&\in H^{m+3}(\Sigma),\\
g&\in H^{m+1}(\Sigma).
\end{aligned}
    \right.
\]

On the other hand, by the definition of $X_2$,
\[
u\in X_2 \implies \left\{ \begin{aligned}
    \partial_t^{\alpha}u|_{t=0}&\in H^{m+3-\alpha}(\Omega),
\,\text{for } \alpha=0,1,2,3,\\
u|_{\Sigma}&\in H^{m+3}(\Sigma),\\
\Box_{c_2}u|_{\Sigma}&\in H^{m+1}(\Sigma).
\end{aligned}
\right.
\]
Hence
\[
\Big(
u|_{t=0}-\psi_{(0)},\,
\ldots,\,
\left.\partial_t^3u\right|_{t=0}-\psi_{(3)},
u|_{\Sigma}-f,\,
\left.\Box_{c_2}u\right|_{\Sigma}-g
\Big)\in X_1.
\]
Thus, all components of $F$ corresponding to the initial and boundary data are well-defined. To make sure $F$ is well-defined, we check 
\[
\mathcal{L}_Au\in E^m,\text{ and }\partial_t^{l}(\mathcal{L}_Au)|_{t=0}=0, \text{ for }l=0,1,2,\dots,m-2. 
\]
Recall that
\[
\mathcal{L}_Au
=(\Box_{c_1}\circ\Box_{c_2})u
+\sum_{i_1,i_2,i_3=0}^{n}
[i_{g_{\frac{1}{c_2}}}f^{(1)}]_{i_1i_2i_3}
D^3_{i_1i_2i_3}u
+\sum_{j=0}^{2}\sum_{i_1,\dots,i_j=0}^{n}
A^{(j)}_{i_1\cdots i_j}(-,u)
D^j_{i_1\cdots i_j}u.
\]
Note that,
\[
\sum_{i_1,i_2,i_3=0}^{n}
[i_{g_{\frac{1}{c_2}}}f^{(1)}]_{i_1i_2i_3}
D^3_{i_1i_2i_3}u
=-\frac{\mathrm{i}}{c_2^2}f^{(1)}\cdot\nabla_{t,x}(\Box_{c_2}u).
\]
Since $u\in X_2$, we have
\[\begin{gathered}
(\Box_{c_1}\circ\Box_{c_2})u\in E^m,\qquad
\Box_{c_2}u\in E^{m+1},\\ 
\text{and}\quad \partial_t^l (\Box_{c_1}\circ\Box_{c_2})u|_{t=0}=0, \quad \text{for } l=0,1,\dots,m-2.
\end{gathered}\]
Also
\[
u\in E^{m+2}\implies D^j_{i_1\dots i_j}u\in E^m,
\,\text{ for }i_j\in\{0,1,\dots,n\},  \text{ and }j=0,1,2.
\]
Therefore, it suffices to verify that, for $l=0,1,\dots,m-2$ and all indices in $\{0,1,\dots,n\}$, the nonlinear coefficients satisfy
\[
\begin{aligned}
    A^{(j)}_{i_1\cdots i_j}(\cdot,u) &\in E^m, \quad \partial_t^{l}A^{(j)}_{i_1\cdots i_j}(\cdot,u)\big|_{t=0}=0, \qquad j=0,1,2,\\
    f^{(1)}_{i_1}(\cdot,u) &\in E^m, \quad \partial_t^{l}f^{(1)}_{i_1}(\cdot,u)\big|_{t=0}=0.
\end{aligned}
\]
Due to the conditions \eqref{Asmp_1}
and \eqref{Asmp_2}, $A^{(j)}_{i_1\cdots i_j}$ can be written pointwise as
\[
A^{(j)}_{i_1\cdots i_j}((t,x),u(t,x))
=
\sum_{k=1}^{\infty}
\partial_z^kA^{(j)}_{i_1\cdots i_j}((t,x),0)
\frac{[u(t,x)]^k}{k!}.
\]
Furthermore,
\[
\begin{aligned}
\left\|
\partial_z^kA^{(j)}_{i_1\cdots i_j}(-,0)
\frac{u^{k}}{k!}
\right\|_{E^m}
&\le C_m^k
\frac{
\|\partial_z^kA^{(j)}_{i_1\cdots i_j}(-,0)\|_{E^m}
\|u\|_{E^m}^k
}{k!} \\
&\le
\frac{C_m^k}{R^k}
\sup_{|z|=R}
\|A^{(j)}_{i_1\cdots i_j}(-,z)\|_{E^m}
\,
\|u\|_{E^m}^k,
\end{aligned}
\]
where the first inequality follows from the Banach algebra property of $E^m$ and the second inequality follows from Cauchy's estimate. Choosing
\[
R=2C_m(\|u\|_{E^m}+1),
\]
we obtain
\[
\frac{C_m\|u\|_{E^m}}{R}<\frac{1}{2}.
\]
Hence, the above series converges absolutely in $E^m$, which implies $A^{(j)}_{i_1\cdots i_j}(-,u(-))\in E^m$, with 
\[
\|A^{(j)}_{i_1\cdots i_j}(-,u(-))\|_{E^m}\leq \sup_{|z|=2C_m(1+\|u\|_{E^m})}\|A^{(j)}_{i_1\cdots i_j}(-,z)\|_{E^m}, 
\]
for $i_j\in\{0,1,\dots,n\}$, and $j=0,1,2$. Following a similar  argument we show that for $i_1\in\{0,1,\dots,n\}$,
\[
f_{i_1}^{(1)}\in E^m,\text{ and } \|f_{i_1}^{(1)}(-,u(-))\|_{E^m}\leq \sup_{|z|=2C_m(1+\|u\|_{E^m})}\|f_{i_1}^{(1)}(-,z)\|_{E^m}.
\]
Therefore, $f^{(1)}\cdot\nabla_{t,x}(\Box_{c_2}u)\in E^m$, as both factors belong to $E^m$ and $E^m$ is a Banach algebra. As $f^{(1)}$ has compactly supported components,
\[
\partial_t^l \{f^{(1)}\cdot\nabla_{t,x}(\Box_{c_2}u)\}|_{t=0}=0,\text{ for }l=0,1,2,\dots,m-2.
\]
Similarly, we show that
\[
A^{(j)}_{i_1\cdots i_j}
D^j_{i_1\cdots i_j}u
\in E^m, \text{ and }\partial_t^l \{A^{(j)}_{i_1\cdots i_j}
D^j_{i_1\cdots i_j}u\}|_{t=0}=0,
\]
for $
\, j=0,1,2,$ and $l=0,1,2,\dots,m-2$.
Therefore, every term in $\mathcal{L}_Au$ belongs to the set 
\[  \Big\{q\in E^m:\partial_t^{l}q|_{t=0}=0, \text{ for } l=0,1,2,\dots,m-2\Big\},   \] 
and hence the first component of $F$ is well-defined too.

\medskip \noindent \emph{Step 2: Local boundedness and holomorphicity.} Next, we show that $F$ is locally bounded. Let $M>0$ and assume that
\[
\|(\psi_{(0)},\dots,\psi_{(3)},f,g)\|_{X_1}
+\|u\|_{X_2}\le M.
\]
Definition of the map $F$ and $\|-\|_{X_3}$ imply
\[
\begin{aligned}
	\|F(\psi_{(0)},\dots,\psi_{(3)},f,g,u)\|_{X_3}
	&=
	\|\mathcal L_Au\|_{E^m}
	+\sum_{\alpha=0}^3
	\|\partial_t^\alpha u|_{t=0}-\psi_{(\alpha)}\|_{H^{m+3-\alpha}(\Omega)}\\
	&\qquad +\|u|_\Sigma-f\|_{H^{m+3}(\Sigma)}
	+\|\Box_{c_2}u|_\Sigma-g\|_{H^{m+1}(\Sigma)}.
\end{aligned}
\]
By the definition of $\mathcal L_A$ and the Banach algebra property of $E^m$, we have
\[
\begin{aligned}
\|\mathcal L_Au\|_{E^m}
&\leq \|(\Box_{c_1}\circ\Box_{c_2})u\|_{E^m}\\
&\quad+C\sum_{i_1=0}^{n}
\|f_{i_1}^{(1)}(-,u)\|_{E^m}
\|(\nabla_{t,x}(\Box_{c_2}u))_{i_1}\|_{E^m}\\
&\quad+C_m\sum_{j=0}^{2}\sum_{i_1,\ldots,i_j=0}^{n}
\|A^{(j)}_{i_1\cdots i_j}(-,u)\|_{E^m}
\|D^j_{i_1\cdots i_j}u\|_{E^m}.
\end{aligned}
\]
Moreover, for $i_1=0,\ldots,n$,
\[
\|(\nabla_{t,x}(\Box_{c_2}u))_{i_1}\|_{E^m}
\leq \|\Box_{c_2}u\|_{E^{m+1}}
\leq \|u\|_{X_2}.
\]
Similarly, for $j=0,1,2$ and $i_1,\ldots,i_j=0,\ldots,n$,
\[
\|D^j_{i_1\cdots i_j}u\|_{E^m}
\leq \|u\|_{E^{m+2}}
\leq \|u\|_{X_2}.
\]
In particular,
\[
\|u\|_{E^m}\leq \|u\|_{X_2}\leq M.
\]
Hence, by the estimates obtained above for the holomorphic coefficients,
there exists a constant $C_{m,M}>0$ such that
\[
\|A^{(j)}_{i_1\cdots i_j}(-,u)\|_{E^m}
+\|f^{(1)}_{i_1}(-,u)\|_{E^m}
\leq C_{m,M},
\]
for $j=0,1,2$ and all admissible indices. Consequently,
\[
\begin{aligned}
\|F(\psi_{(0)},\ldots,\psi_{(3)},f,g,u)\|_{X_3}
&\leq C_{m,M}
\Bigl(
\|u\|_{X_2}
+\|(\psi_{(0)},\ldots,\psi_{(3)},f,g)\|_{X_1}
\Bigr)\\
&\leq C_{m,M}M<\infty.
\end{aligned}
\]
Thus, $F$ is locally bounded on $X_1\times X_2$.

Next, we verify that $F$ is weakly holomorphic. To that end, we show that for any
\[
(\psi_{(0)},\dots,g,u),(\Bar{\psi}_{(0)},\dots,\Bar{g},\Bar{u})\in X_1\times X_2,
\]
the map
\[
\lambda\mapsto
F\big((\psi_{(0)},\dots,g,u)
+\lambda(\Bar{\psi}_{(0)},\dots,\Bar{g},\Bar{u})\big)
\]
is holomorphic in a neighborhood of the origin with values in $X_3$. 
Since all components of $F$ except the first are linear, it suffices to establish the holomorphicity of the first component. For this, we consider the following maps:
\[
\lambda\mapsto
A^{(j)}_{i_1\dots i_j}\big(-,u(-)+\lambda \Bar{u}(-)\big), \text{ and } \lambda\longmapsto
f^{(1)}_j\big(-,u(-)+\lambda \Bar{u}(-)\big)
\]
are holomorphic for $\lambda$ in a neighborhood of the origin with values in $E^m$. This follows from the convergence of the series
\[
\sum_{k=1}^{\infty}
\frac{\partial_z^kA^{(j)}_{i_1\dots i_j}(-,0)}{k!}
\big[u(-)+\lambda \Bar{u}(-)\big]^k, \text{ and }\sum_{k=1}^{\infty}
\frac{\partial_z^kf^{(1)}_j(-,0)}{k!}
\big[u(-)+\lambda \Bar{u}(-)\big]^k
\]
in $E^{m}$, locally uniformly in $\lambda\in\mathbb{C}$. Hence, $F$ is holomorphic on $X_1\times X_2$.

\medskip \noindent \emph{Step 3: Linearized isomorphism.} Clearly, $F(0,\dots ,0)=0$. See that, 
\[
\partial_uF(0,\dots,0):X_2\to X_3, \, \text{ is defined by }
\]
\[
\partial_uF(0,\dots ,0)v=(\Box_{c_1}\circ \Box_{c_2}v, v|_{t=0},\dots ,\partial_t^3v|_{t=0}, v|_{\Sigma}, \Box_{c_2}v|_{\Sigma}),\, v\in X_2.
\]
Now we show that $\partial_uF(0,\dots ,0)$ is a linear isomorphism. Linearity is obvious from the definition of $\partial_uF(0,\dots,0)$. To show the above map is injective, it is enough to show that the following IBVP has a trivial solution
\begin{equation}\label{IBVP_trv}
     \left\{\begin{array}{cc}
     (\Box_{c_1}\circ \Box_{c_2})u=0, & \text{ in } Q,\\
     \partial_{t}^{\alpha}u|_{t=0}=0,& \text{ in } \Omega \times\{0\},\\(u,\Box_{c_2} u)=(0,0),& \text{ on } \Sigma.
     \end{array}\right.
\end{equation} 

Now, the above IBVP can be rewritten using a system of IBVPs
\[
\begin{aligned}
\left\{\begin{aligned}
    \Box_{c_1}p &= 0 && \text{ in } Q,\\
    \partial_t^{\alpha}\big|_{t=0} p &= 0 && \text{ in } \Omega\times \{0\},\ \alpha=0,1,\\
    p &= 0 && \text{ on } \Sigma,
\end{aligned}\right.
\qquad
\left\{\begin{aligned}
    \Box_{c_2}u &= p && \text{ in } Q,\\
    \partial_t^{\alpha}\big|_{t=0} u &= 0 && \text{ in } \Omega\times \{0\},\ \alpha=0,1,\\
    u &= 0 && \text{ on } \Sigma.
\end{aligned}\right.
\end{aligned}
\]

Define the energy functional
\[
E_p(t)
=
\int_{\Omega}
\left(
|\partial_t p(t,x)|^2
+
c_1^2|\nabla_x p(t,x)|^2
\right)\,\mathrm{d}x,
\qquad t\in[0,T].
\]
Differentiating with respect to $t$ and integrating by parts, we obtain
\[
\begin{aligned}
E_p^{\prime}(t)
&=
2\operatorname{Re}\int_{\Omega}
\left(
\partial_t^2p\,\overline{\partial_t p}
+
c_1^2\nabla_xp\cdot
\overline{\nabla_x\partial_t p}
\right)\,\mathrm{d}x\\
&=
2\operatorname{Re}\int_{\Omega}
\left(
\partial_t^2p-c_1^2\Delta_xp
\right)\overline{\partial_t p}\,\mathrm{d}x\\
&\quad+
2c_1^2\operatorname{Re}\int_{\partial\Omega}
\partial_\nu p\,\overline{\partial_t p}\,\mathrm{d}S\\
&=
2\operatorname{Re}\int_{\Omega}
(\Box_{c_1}p)\,\overline{\partial_t p}\,\mathrm{d}x\\
&=0.
\end{aligned}
\]
Here the boundary integral vanishes because $p|_{\Sigma}=0$
implies $\partial_t p|_{\Sigma}=0$, and the last equality follows from $\Box_{c_1}p=0$. Hence $E_p(t)=$ constant, for all $t\in[0,T].$ Since $p(0,\cdot)=\partial_t p(0,\cdot)=0$, we have
$E_p(0)=0$. Therefore, $E_p(t)=0$ for all $t\in[0,T]$. Since the energy is non-negative, we obtain
\[
\partial_t p=0
\qquad\text{and}\qquad
\nabla_x p=0
\quad \text{in }Q.
\]
Together with $p(0,\cdot)=0$, this implies $p=0$ in $Q$.
Consequently, $u$ satisfies
\[
\begin{cases}
\Box_{c_2}u=0 & \text{in }Q,\\
u(0,\cdot)=0,\quad \partial_tu(0,\cdot)=0
& \text{in }\Omega,\\
u=0 & \text{on }\Sigma.
\end{cases}
\]
Applying the same energy argument to $u$, we obtain $u=0$
in $Q$. Therefore,
$\partial_u F(0,\ldots,0)$ is injective.

Surjectivity of the map $\partial_{u}F(0,\dots,0)$ is equivalent to showing that for $(q,\psi_{(0)},\dots,\psi_{(3)},f,g)\in X_3$, the following IBVP has a solution
\begin{equation}\label{IBVP_non_trv2}
    \left\{ \begin{array}{cc}
     (\Box_{c_1}\circ \Box_{c_2})u=q, & \text{ in } Q,\\
     \partial_{t}^{\alpha}u|_{t=0}=\psi_{(\alpha)},& \text{ in } \Omega \times\{0\}, \, \text{ for } \alpha =0,1,2,3,\\(u,\Box_{c_2} u)=(f,g),& \text{ on } \Sigma.
\end{array}\right.
\end{equation} 
The above IBVP can be rewritten as the following systems of IBVPs \eqref{prothom_tukro} and \eqref{dwitiyo_tukro}. We start with IBVP \eqref{prothom_tukro}. Note that
\[\begin{gathered}
q\in E^m,\, \partial_t^{l}q|_{t=0}=0,\text{ for }l=0,1,2,\dots,m-2,\\
w^{(\alpha)}\in H^{m+1-\alpha}(\Omega), \quad \text{for } \alpha=0,1,\, g\in H^{m+1}(\Sigma).
\end{gathered}\]
Moreover, $q$, $g$, and $w^{(\alpha)}$ satisfy the compatibility conditions up to order $m$, as $g$ and $\psi_{(\alpha)}$, for $\alpha=0,1,2,3$ satisfy \eqref{CC1}. Therefore, by Proposition \ref{prop:wave}, with $c=c_2$, the solution
$p$ to \eqref{prothom_tukro} belongs to a subspace of $E^{m+1}$ and
satisfies $\partial_\nu p|_{\Sigma}\in H^{m}(\Sigma)$.

We proceed similarly for the IBVP \eqref{dwitiyo_tukro}. Note that, 
\[
p\in E^{m+1},\, \psi_{(\alpha)}\in H^{m+3-\alpha}(\Omega)\subset H^{m+2-\alpha}(\Omega), \text{ for } \alpha=0,1,\,f\in H^{m+3}(\Sigma)\subset H^{m+2}(\Sigma).
\]
Moreover $p,\,\psi_{(\alpha)}$, for $\alpha=0,1$, $f$ satisfy the compatibility conditions \eqref{CC2}. Therefore, applying Proposition \ref{prop:wave} with $c=c_1$, we obtain a solution of \eqref{dwitiyo_tukro}, $u\in E^{m+2}$ such that $\partial_{\nu}u|_{\Sigma}\in H^{m+1}(\Sigma)$, which is also a solution of  \eqref{IBVP_non_trv},
which yields $u\in X_2$. The above argument guarantees the surjectivity of the map $\partial_uF(0,\ldots,0)$.

\medskip \noindent \emph{Step 4: Implicit Function Theorem.}
By the implicit function theorem, there exist $(\delta>0$ and a holomorphic map
$$
S:U_\delta\to X_2
$$
such that, for every
$$
(\psi_{(0)},\ldots,\psi_{(3)},f,g)\in U_\delta,
$$
we have
$$
F\bigl((\psi_{(0)},\ldots,\psi_{(3)},f,g),
S(\psi_{(0)},\ldots,\psi_{(3)},f,g)\bigr)=0.
$$
Since $S$ is holomorphic, it is locally Lipschitz near the origin. Denoting
$$
u=S(\psi_{(0)},\ldots,\psi_{(3)},f,g),
$$
we obtain, for some constant $C>0$,
$$
\begin{aligned}
\|u\|_{X_2}
&=\bigl\|S(\psi_{(0)},\ldots,\psi_{(3)},f,g)-S(0,\ldots,0)\bigr\|_{X_2}\\
&\leq C\bigl\|(\psi_{(0)},\ldots,\psi_{(3)},f,g)\bigr\|_{X_1}.
\end{aligned}
$$
In particular, by choosing $U_\delta$ sufficiently small, we obtain
$$
\|u\|_{E^{m+2}}\leq C\delta.
$$
\end{proof}

\section{Density result}\label{Sec_4}
In this section, we prove Theorem ~\ref{Main-thm2} by choosing suitable solutions of the bi-wave equation \eqref{biwave} in the integral identity \eqref{maineq2} and reducing it to identities involving the momentum light ray transform. We divide the proof into three steps.
\medskip

\textit{Step 1:}
Set
\[
d_i:=\left(\frac{1}{c_i},-\omega\right), \text{ for } i=1,2.
\]
Since \eqref{maineq2} holds for all $v^{(l)}$, $l=0,1,2$, satisfying \eqref{bi-wave}, we make the following choices: 
\begin{equation}\label{GO_choice_Step1}
    \left\{
    \begin{aligned}
        v^{(0)} &= e^{\frac{\phi}{h}}( a+hr),\\
        v^{(1)} &= e^{-\frac{\phi}{h}},\\
        v^{(2)} &= [(t,x)\cdot d_2]^k, \qquad \text{ for }k=0,1,2,3,
    \end{aligned}
    \right.
\end{equation}
where $\phi(t,x)=(t,x)\cdot(c_2,\omega)$ and $a, r$ are as in Proposition~\ref{Prop-GO} with $c=c_{2}$. In particular,
\[
a(t,x)=e^{-\mathrm{i}(t,x)\cdot\zeta},
\qquad\text{where }
\zeta \perp d_2, \quad 
\mbox{and}\quad \|r\|_{H^1_{scl}(Q)} \leq M.
\]
Substituting \eqref{GO_choice_Step1} into \eqref{maineq2}, multiplying the
resulting identity by $h^3$, and letting $h\to0$, we obtain
\begin{equation}\label{Id1}
\begin{aligned}
\sum_{i_1,i_2,i_3=0}^n
(c_2,\omega)_{i_1}(c_2,\omega)_{i_2}(c_2,\omega)_{i_3}
\int_Q
F^{(3)}_{i_1i_2i_3}(t,x)
[(t,x)\cdot d_2]^k
a(t,x)\,\mathrm{d}t\,\mathrm{d}x
=0.
\end{aligned}
\end{equation}
Since the components of $F^{(3)}$ are compactly supported in $Q$, we  smoothly extend
them by zero to $\R^{1+n}$. 
Now decompose $\R^{1+n}$ as follows. Every $(t,x)\in\R^{1+n}$ can be written uniquely as
\[
(t,x)=l+r d_2,
\qquad
l\in d_2^\perp, \quad r \in \R.
\]
Since $\zeta \perp d_{2}$, we have
\[
(t,x)\cdot \zeta = l\cdot \zeta, \qquad\text{and }(t,x)\cdot d_{2}=r\left(1+\frac{1}{c_{2}^2}\right).
\]
Using this decomposition, \eqref{Id1} takes the form
\begin{equation*}
\int_{d_2^{\perp}}e^{-\mathrm{i}l\cdot \zeta}\sum_{i_{1},i_{2},i_{3}=0}^{n}(c_2,\omega)_{i_1}(c_2,\omega)_{i_2}(c_2,\omega)_{i_3} \int_{\R} r^{k}\left(1+\frac{1}{c_{2}^2}\right)^{k}F^{(3)}_{i_1i_2i_3}(l+r d_2) \,\mathrm{d}r\,\mathrm{d}l=0.
\end{equation*}

The left hand side of the above equation can be written as the Fourier transform, over the hyperplane $d_2^{\perp}$, of a function of $l \in d_2^{\perp}$:
\[
\mathcal{F}_{d_2^{\perp}}\Big( \sum_{i_1,i_2,i_3=0}^n (c_2,\omega)_{i_1}(c_2,\omega)_{i_2}(c_2,\omega)_{i_3} \int_{\R} r^{k}F^{(3)}_{i_1i_2i_3}(l+r d_2)\,dr\Big)(\zeta)=0, \qquad \zeta \in d_2^{\perp}.
\]
Therefore injectivity of the Fourier transform yields
\[
\sum_{i_1,i_2,i_3=0}^n (c_2,\omega)_{i_1}(c_2,\omega)_{i_2}(c_2,\omega)_{i_3} \int_{\R} r^{k}F^{(3)}_{i_1i_2i_3}(l+r d_2)\,\mathrm{d}r=0 \qquad \text{for all } l\in d_2^{\perp}.
\]
Equivalently, for every $l\in d_2^{\perp}$,
\[
\sum_{i_1,i_2,i_3=0}^n \Big(\tfrac{1}{c_2},-\omega\Big)_{i_1}\Big(\tfrac{1}{c_2},-\omega\Big)_{i_2}\Big(\tfrac{1}{c_2},-\omega\Big)_{i_3} \int_{\R} r^{k}\,\overline{F}^{(3)}_{i_1i_2i_3}(l+r d_2)\,\mathrm{d}r=0.
\]
where
\begin{equation}\label{def_bar_A3}
\begin{aligned}
\overline{F}^{(3)}_{i_1i_2i_3}
:=\begin{cases}
c_2^{6} F^{(3)}_{000},
& \text{if } i_1=i_2=i_3=0,\\[2mm]
-c_2^4 F^{(3)}_{i_1i_2i_3},
& \text{if exactly one of } i_1,i_2,i_3 \text{ is non-zero},\\[2mm]
c_2^2 F^{(3)}_{i_1i_2i_3},
& \text{if exactly two of } i_1,i_2,i_3 \text{ are non-zero},\\[2mm]
-F^{(3)}_{i_1i_2i_3},
& \text{if } i_1,i_2,i_3\neq 0.
\end{cases}
\end{aligned}
\end{equation}
where \(i_1,i_2,i_3\in\{0,1,\ldots,n\}\).
That is,
\[
L_{\frac{1}{c_2}}^{3,k}\overline{F}^{(3)}(l,-\omega) = 0,
\quad l \in d_2^{\perp},\, \text{ for }k=0,1,2,3.
\]
We next extend the above identity to all points in $\R^{1+n}$. For any $y\in \R^{1+n}$, we write 
\[
y=l+s_{0}d_{2}, \qquad l\in d_2^\perp, \quad s_0\in\R.
\]
By change of variable in the definition of the MLRT
\[
L_{\frac{1}{c_2}}^{m,k}f^{(m)}(l+s_{0}d_{2},-\omega)= \sum_{j=0}^{k}\binom{k}{j}(-s_{0})^{k-j}
L_{\frac{1}{c_2}}^{m,j}f^{(m)}(l,-\omega).
\]
Since
\[
L_{\frac{1}{c_2}}^{3,j}\overline F^{(3)}(l,-\omega)=0,
\qquad j=0,1,2,3, \qquad \text { for every $l\in d_2^\perp$, }
\]
it follows that
\[
L_{\frac{1}{c_2}}^{3,k}\overline{F}^{(3)}(y,-\omega)=0,
\qquad \text{ for all }
y\in\R^{1+n}, \quad \omega \in \mathbb{S}^{n-1}, \quad k =0,1,2,3.
\]
Since $\omega\in \S^{n-1}$ is arbitrary, it follows that
\begin{equation}\label{MLRT_3_0}
L_{\frac{1}{c_2}}^{3,k} \overline{F}^{(3)}((t,x),\omega) = 0
\quad \text{ for all }(t,x)\in \R^{1+n},\, \omega \in \S^{n-1},
\text{ for }k=3.
\end{equation}
Therefore, by Proposition~\ref{thm_fullsph}, we obtain
\[
\overline{F}^{(3)}=i_{g_{c_2}}f^{(1)}, \text{ for some } f^{(1)}\in C_c^{\infty}(\R^{1+n};S^1).
\]
Since $\overline{F}^{(3)}=i_{g_{c_2}}f^{(1)}$, using the definition of
$i_{g_{c_2}}$ and the fact that $g_{c_2}(d_2,d_2)=0$, we obtain
\[
\sum_{i_1,i_2,i_3=0}^{n}
F^{(3)}_{i_1i_2i_3}
(c_2,\omega)_{i_1}
(c_2,\omega)_{i_2}
(c_2,\omega)_{i_3}
=
\sum_{i_1,i_2,i_3=0}^{n}
\overline{F}^{(3)}_{i_1i_2i_3}
(d_2)_{i_1}
(d_2)_{i_2}
(d_2)_{i_3}
=0.
\]
Continuing the same arguments, we substitute \eqref{GO_choice_Step1} into
\eqref{maineq2}, multiply first by $h^2$, and let $h\to0$, we obtain

\[
\overline F^{(2)}=i_{g_{c_2}}f^{(0)},\text{ for some  }f^{(0)}\in C_c^{\infty}(Q),
\]
where
\begin{equation}\label{def_bar_A2}
\overline F^{(2)}_{i_1i_2}
=
\left\{
\begin{aligned}
&c_2^4F^{(2)}_{00},
&&\text{if both indices are zero},\\
&-c_2^2F^{(2)}_{i_10},
&&\text{if exactly one index is non-zero},\\
&F^{(2)}_{i_1i_2},
&&\text{if both indices are non-zero},
\end{aligned}
\right.
\end{equation}
where \(i_1,i_2,i_3\in\{0,1,\ldots,n\}\).
Repeating the same arguments after multiplying by $h^1$ and $h^0$, respectively, and then letting $h\to 0$, Proposition~\ref{thm_fullsph} with $c=c_2$ yields
\begin{equation}\label{step1_A1_A0}
    F^{(1)}=0 \quad \mbox{ and } \quad F^{(0)}=0.
\end{equation}

\medskip
\textit{Step 2:}
In this step, we deal with $f^{(1)}$. At this point, the integral identity \eqref{maineq2} have been reduced into
\begin{equation}\label{Id3}
\sum_{j=2}^3\sum_{i_1,\dots,i_j=0}^n
\int_Q F^{(j)}_{i_1\dots i_j}v^{(0)} \left[
v^{(1)}D^j_{i_1\dots i_j}v^{(2)} +v^{(2)}D^j_{i_1\dots i_j}v^{(1)}\right] \,\mathrm{d}t\,\mathrm{d}x=0,
\end{equation}
where 
\[\left\{
\begin{aligned}
   \overline{F}^{(3)}&=i_{g_{c_2}}f^{(1)}, \text{ for some } f^{(1)}\in C_c^{\infty}(Q;S^1),\\
   \overline{F}^{(2)}&=i_{g_{c_2}}f^{(0)},\text{ for some } f^{(0)}\in C_c^{\infty}(Q).
\end{aligned}\right.
\]
See \eqref{def_bar_A3}, \eqref{def_bar_A2} for the relation between $F^{(i)}$ and $\overline{F}^{(i)}$, for $i=2,3$.
Due to these forms of $F^{(3)}$ and $F^{(2)}$, \eqref{Id3} becomes 
\begin{equation}\label{Id4}
\begin{aligned}
    -\frac{\mathrm{i}}{c_2^4}\int_Q &v^{(0)}\Big[v^{(2)}\big\{ f^{(1)}_0\partial_t-c_2^2\sum_{i_1=0}^nf^{(1)}_{i_1}\partial_{i_1}\big\}(\Box_{c_2}v^{(1)})
    \\
    & +v^{(1)}\big\{ f^{(1)}_0\partial_t-c_2^2\sum_{i_1=0}^nf^{(1)}_{i_1}\partial_{i_1}\big\}(\Box_{c_2}v^{(2)}) \Big] \D t \D x\\ & + \frac{1}{c_2^2}\int_Q f^{(0)}v^{(0)}\Big\{ v^{(1)}\Box_{c_2}v^{(2)}+v^{(2)}\Box_{c_2}v^{(1)}\Big\}\D t \D x=0.
\end{aligned}
\end{equation}
Recall that $v^{(1)}$ satisfies
$(\Box_{c_1}\circ\Box_{c_2})v^{(1)}=0$. We write
\[
\Box_{c_1}v=0,
\qquad
\Box_{c_2}v^{(1)}=v.
\]
Proposition~\ref{Prop-GO} allows us to choose a solution $v$ of the form
\[
\Box_{c_2}v^{(1)}=v=e^{\frac{\phi_1}{h}}(a_1+hr_1),
\]
where 
\[
\phi_{1}(t,x)=(t,x)\cdot(c_1,\omega), \qquad a_1(t,x)=e^{-\mathrm{i}(t,x)\cdot\zeta_1},
\qquad
\zeta_1\perp d_1.
\]
Also we choose
\[
v^{(0)}=e^{-\frac{\phi_1}{h}},
\qquad
v^{(2)}=
\left\{(t,x)\cdot
d_1\right\}^k,
\qquad k=0,1.
\]
Substituting these expressions for \(v
^{(0)}\), \(v^{(1)}\), and \(v^{(2)}\) into \eqref{Id4}, multiplying the resulting integral identity by \(h\), and taking the limit as \(h\to 0\), we obtain 
\begin{equation}
 \frac{1}{c_2^4}\int_Q \Big[(t,x)\cdot d_1\Big]^k \Big(-c_1f^{(1)}_0+\sum_{i_1=1}^nc_2^2\om_{i_1}f^{(1)}_{i_1} \Big) e^{-i(t,x)\cdot \zeta_1} \,\mathrm{d}t\,\mathrm{d}x=0, \qquad \text { for } k=0,1.
\end{equation}
We define
\[
\widetilde{f}^{(1)}_0
:=c_1^2f^{(1)}_0,
\qquad
\widetilde{f}^{(1)}_i
:=c_2^2f^{(1)}_{i},
\quad i=1,\dots,n.
\]
Following the same procedure mentioned in step 1, we obtain
\[
L_{\frac{1}{c_1}}^{1,k}\widetilde{f}^{(1)}=0,
\qquad k=0,1.
\]
By Proposition~\ref{thm_fullsph}, we obtain $\widetilde{f}^{(1)}=0$ and hence $f^{(1)}=0$. Consequently, $\overline F^{(3)}=0$ and hence $F^{(3)}=0$.

\medskip
\textit{Step 3:}
We now show that $f^{(0)}=0$. Note that \eqref{Id4} becomes
\begin{equation}\label{Id4b}
 \frac{1}{c_2^2}\int_Q f^{(0)}v^{(0)}\Big\{ v^{(1)}\Box_{c_2}v^{(2)}+v^{(2)}\Box_{c_2}v^{(1)}\Big\} \,\mathrm{d}t\,\mathrm{d}x=0
\end{equation}
We choose
\[
v^{(0)}=e^{-\frac{\phi_1}{h}},
\qquad
\Box_{c_2}v^{(1)}=e^{\frac{\phi_1}{h}}(a_1+hr_1),
\qquad
v^{(2)}=1,
\]
where $\phi_1$ and $a_1$ are as in Step~2. Since $D^2v^{(2)}=0$, \eqref{Id4b} becomes
\[
\int_Q f^{(0)}(a_1+hr_1)\,\mathrm{d}t\,\mathrm{d}x=0.
\]
Letting $h\to0$ and extending the integral over $\R^{1+n}$ as $f^{(0)}$ is compactly supported, we obtain
\[
\int_{\R^{1+n}}
f^{(0)}(t,x)e^{-\mathrm{i}(t,x)\cdot\zeta_1}\,
\mathrm{d}t\,\mathrm{d}x=0,
\qquad
\text { for all }
\zeta_1\perp d_1, \quad \omega\in \S^{n-1}.
\]
Thus,
\[
\widehat{f^{(0)}}(\zeta_1)=0,
\qquad \text { for all }
\zeta_1\perp d_1, \quad \omega\in \S^{n-1}.
\]
By the Fourier-slice theorem \cite[Lemma~2.1]{bhattacharyya_Tuhin_Suman2025}, we obtain $L_{\frac{1}{c_1}}^{0,0}f^{(0)}=0$. Now, Proposition~\ref{thm_fullsph} gives $f^{(0)}=0$. Hence, $\overline{F}^{(2)}=0$, and therefore $F^{(2)}=0$. This completes the proof of Theorem~\ref{Main-thm2}.

\section{Inverse problem}\label{Sec_5}
In this section, we prove Theorem~\ref{Main-thm1} under the assumption that the IBVP \eqref{IBVP_Non-lin_biwave} is wellposed for $\psi_{0}(x),\cdots,\psi_{3}(x),f(t,x),g(t,x)$ small enough. Theorem \ref{Wellposedness-thm} provides a sufficient condition for the wellposedness. We start with higher-order linearization of the input-output map, similar to \cite[Section~5]{BKSU2023} and \cite[Section~4.1]{ABK2026}.
By assumptions ~\ref{Asmp_1} and ~\ref{Asmp_2}, it suffices to show that
\begin{equation}\label{induction}
\PD_z^k A^{(j)}(\cdot,0)
=
\PD_z^k\widetilde A^{(j)}(\cdot,0)
\quad\text{in }Q,
\end{equation}
for all $k\geq1$ and $j=0,1,2,3$.  We establish \eqref{induction} by induction on $k$.

Let $\epsilon=(\epsilon_1,\dots,\epsilon_m)\in\mathbb{R}^m$, where $m\geq 2$. Consider the IBVP \eqref{IBVP_Non-lin_biwave} associated to the operators $\mathcal{L}_A$ and $\mathcal{L}_{\widetilde{A}}$, with initial and boundary data of the form
$$
\begin{aligned}
\psi_{(\alpha)}
&=\sum_{i=1}^{m}\epsilon_i \psi_{(\alpha)}^i,
&&\psi_{(\alpha)}^i\in H^{m+3-\alpha}(\Omega),
&&\alpha=0,1,2,3,\\
f&=\sum_{i=1}^{m}\epsilon_i f_i,
&&f_i\in H^{m+3}(\Sigma),\\
g&=\sum_{i=1}^{m}\epsilon_i g_i,
&&g_i\in H^{m+1}(\Sigma).
\end{aligned}
$$
For sufficiently small $|\epsilon|$, the IBVP \eqref{IBVP_Non-lin_biwave} admits unique solutions $u(\cdot,\epsilon),\widetilde{u}(\cdot,\epsilon)\in E^{m+2}$, corresponding to the operators $\mathcal{L}_A$ and $\mathcal{L}_{\widetilde{A}}$, respectively, defined in \eqref{Operator}.

We first consider the case for $m=2$. Let $u(-,\epsilon)$ denote the unique small solution of
\begin{equation} \label{IBVP_u_r}
\left\{
\begin{aligned}
\mathcal{L}_{A}u &= 0,
&& \text{in } Q,\\
\partial_t^\alpha u\big|_{t=0}
&= \sum_{i=1}^{2}\epsilon_i \psi_{(\alpha)}^i,
&& \text{in } \Omega\times\{0\},\quad \alpha=0,1,2,3,\\
(u,\Box_{c_2}u)
&= \left(\sum_{i=1}^{2}\epsilon_i f_i,\,
\sum_{i=1}^{2}\epsilon_i g_i\right),
&& \text{on } \Sigma.
\end{aligned}
\right.
\end{equation}
Similarly, let $\widetilde{u}(-,\epsilon)$ denote the unique small solution of the same IBVP with $\mathcal{L}_{A}$ replaced by $\mathcal{L}_{\widetilde{A}}$. At $\epsilon=0$, both the initial and boundary data of \eqref{IBVP_u_r} are zero. Since solutions of \eqref{IBVP_u_r} are unique by Theorem~\ref{Wellposedness-thm}, we conclude that $u((t,x),0)=0$. Differentiating \eqref{IBVP_u_r} with respect to $\epsilon_l$, $l=1,2$, at $\epsilon=0$, and using $u((t,x),0)=0$, we obtain
\begin{equation} \label{BVP_hom}
\left\{
\begin{aligned}
&(\Box_{c_1}\circ \Box_{c_2}) (\partial_{\epsilon_l}u|_{\epsilon=0})= 0, 
\quad &&\text{in } Q, \\[1ex]
&\partial_t^\alpha (\partial_{\epsilon_l}u|_{\epsilon=0}) \big|_{t=0} = \psi_{(\alpha)}^l,
\quad &&\text{in } \Omega \times \{0\}, \quad \text{for } \alpha = 0,1,2,3, \\[1ex]
&((\partial_{\epsilon_l}u|_{\epsilon=0}) ,\; \Box_{c_2} (\partial_{\epsilon_l}u|_{\epsilon=0}) ) = (f_l,\; g_l),
\quad &&\text{on } \Sigma.
\end{aligned}
\right.
\end{equation}
The above linear IBVP admits a unique solution independent of the choice of operator, $\mathcal{L}_{A}$ or $\mathcal{L}_{\widetilde{A}}$. We denote this common solutions by $\partial_{\epsilon_l}u|_{\epsilon=0} = v^{(l)}$, $l=1,2$.

Applying 
$\partial_{\epsilon_1}\partial_{\epsilon_2}\big|_{\epsilon=0}$
to \eqref{IBVP_u_r}, we obtain
\begin{equation} \label{IBVP_w}
\left\{
\begin{aligned}
&(\Box_{c_1}\circ \Box_{c_2}) w+ \sum_{j=0}^{3} \sum_{i_1,\dots,i_j=0}^{n}
\partial_z A_{i_1 \dots i_j}^{(j)}(-,0)
\left[
v^{(1)} D_{i_1 \dots i_j}^{j} v^{(2)}
+ v^{(2)} D_{i_1 \dots i_j}^{j} v^{(1)}
\right]= 0, \text{ in } Q, \\
 &\partial_t^{\alpha} w|_{t=0}
= 0,\,\,\text{in } \Omega\times\{0\},\text{ for }\alpha=0,1,2,3, \\[1ex]
&(w,\; \Box_{c_2}w)=(0,\;0),
\quad \text{on } \Sigma.
\end{aligned}
\right.
\end{equation}
Here, $w=\left.
\partial_{\epsilon_1}\partial_{\epsilon_2}u
\right|_{\epsilon=0}$. Similarly, differentiating the IBVP corresponding to
$\mathcal{L}_{\widetilde{A}}$, we obtain
\begin{equation}\label{IBVP_w_tilde}
\left\{
\begin{aligned}
&(\Box_{c_1}\circ \Box_{c_2}) \widetilde{w}
+ \sum_{j=0}^{3} \sum_{i_1,\dots,i_j=0}^{n}
\partial_z \widetilde{A}_{i_1 \dots i_j}^{(j)}(-,0)
\left[
v^{(1)} D_{i_1 \dots i_j}^{j} v^{(2)}
+ v^{(2)} D_{i_1 \dots i_j}^{j} v^{(1)}
 \right] = 0,
\quad \text{in } Q, \\
&\partial_t^{\alpha} \widetilde{w}|_{t=0}
= 0,
\quad \text{in } \Omega\times\{0\},\text{ for }\alpha=0,1,2,3,\\
&(\widetilde{w},\; \Box_{c_2}\widetilde{w})=(0,\;0),
\quad \text{on } \Sigma,
\end{aligned}
\right.
\end{equation}
where $\widetilde{w}=
\partial_{\epsilon_1}\partial_{\epsilon_2}\widetilde{u}|_{\epsilon=0}$.

Subtracting \eqref{IBVP_w_tilde} from \eqref{IBVP_w}, we obtain
\begin{equation}\label{IBVP_w1}
\left\{
\begin{aligned}
&(\Box_{c_1}\circ\Box_{c_2})(w-\widetilde{w})
\\
&\quad
+\sum_{j=0}^{3}\sum_{i_1,\dots,i_j=0}^{n}
\partial_z\left(
A_{i_1\dots i_j}^{(j)}
-\widetilde{A}_{i_1\dots i_j}^{(j)}
\right)
\left(
v^{(1)}D_{i_1\dots i_j}^{j}v^{(2)}
+v^{(2)}D_{i_1\dots i_j}^{j}v^{(1)}
\right)
=0,
\quad \text{in }Q,\\[1ex]
&\left.\partial_t^\alpha(w-\widetilde{w})\right|_{t=0}=0,
\quad \text{in }\Omega\times\{0\},
\quad \alpha=0,1,2,3,\\[1ex]
&(w-\widetilde{w},\,
\Box_{c_2}(w-\widetilde{w}))=(0,0),
\quad \text{on }\Sigma.
\end{aligned}
\right.
\end{equation}
Let $v^{(0)}$ satisfy
\begin{equation}\label{bi-wave}
(\Box_{c_1}\circ\Box_{c_2})v^{(0)}=0, \quad \mbox{in}\quad Q.
\end{equation}
Multiplying the PDE in \eqref{IBVP_w1} by $v^{(0)}$ and
integrating over $Q$, we obtain
\begin{equation}\label{int_id_w}
\begin{aligned}
&\int_Q
(\Box_{c_1}\circ\Box_{c_2})
(w-\widetilde{w})\,v^{(0)}\\
&\quad+
\sum_{j=0}^{3}\sum_{i_1,\dots,i_j=0}^{n}
\int_Q
\partial_z\left[
A_{i_1\dots i_j}^{(j)}
-\widetilde{A}_{i_1\dots i_j}^{(j)}
\right]
\left[
v^{(1)}D_{i_1\dots i_j}^{j}v^{(2)}
+v^{(2)}D_{i_1\dots i_j}^{j}v^{(1)}
\right]v^{(0)}\mathrm{d}t \, \mathrm{d}x=0.
\end{aligned}
\end{equation}

By hypothesis, the input-output maps $\Lambda_A$ and
$\Lambda_{\widetilde{A}}$ coincide on $U_\delta$ (See definition in \eqref{U_delta}). Consequently, for
sufficiently small $\epsilon$, we have
\begin{equation*}
\begin{aligned}
&\Lambda_{A}\left(
\sum_{i=1}^{2}\epsilon_i \psi_{(0)}^i,\dots,
\sum_{i=1}^{2}\epsilon_i \psi_{(3)}^i,
\sum_{i=1}^{2}\epsilon_i f_i,
\sum_{i=1}^{2}\epsilon_i g_i
\right)\\
&\qquad =
\Lambda_{\widetilde{A}}\left(
\sum_{i=1}^{2}\epsilon_i \psi_{(0)}^i,\dots,
\sum_{i=1}^{2}\epsilon_i \psi_{(3)}^i,
\sum_{i=1}^{2}\epsilon_i f_i,
\sum_{i=1}^{2}\epsilon_i g_i
\right).
\end{aligned}
\end{equation*}
It follows that
\begin{equation*}
\left\{
\begin{aligned}
&\partial_t^\alpha u=\partial_t^\alpha \widetilde{u},
&&\text{at }t=T,\quad \alpha=0,1,2,3,\\
&\partial_\nu u=\partial_\nu \widetilde{u},
&&\text{on }\Sigma,\\
&\partial_\nu\Box_{c_2}u
=\partial_\nu\Box_{c_2}\widetilde{u},
&&\text{on }\Sigma.
\end{aligned}
\right.
\end{equation*}
Applying
$\partial_{\epsilon_1}\partial_{\epsilon_2}\big|_{\epsilon=0}$
to these identities, we obtain
\begin{equation}\label{DN_cond2}
\left\{
\begin{aligned}
&\partial_t^\alpha w=\partial_t^\alpha\widetilde{w},
&&\text{at }t=T,\quad \alpha=0,1,2,3,\\
&\partial_\nu w=\partial_\nu\widetilde{w},
&&\text{on }\Sigma,\\
&\partial_\nu\Box_{c_2}w
=\partial_\nu\Box_{c_2}\widetilde{w},
&&\text{on }\Sigma.
\end{aligned}
\right.
\end{equation}
Performing integration by parts on the first term of \eqref{int_id_w}, together with the initial and boundary conditions, the identities in \eqref{DN_cond2}, and \eqref{bi-wave} shows that the first integral vanishes. Consequently, we obtain
\begin{equation}\label{integral_eq1}
\begin{aligned} \sum_{j=0}^{3}\sum_{i_1,\dots,i_j=0}^{n}\int_{Q}\partial_z\left[ A_{i_1 \dots i_j}^{(j)}- \widetilde{A}_{i_1 \dots i_j}^{(j)} \right] [v^{(1)}D_{i_1 \dots i_j}^{j}v^{(2)}+v^{(2)}D_{i_1 \dots i_j}^{j}v^{(1)}]v^{(0)} \mathrm{d}t \, \mathrm{d}x=0.
\end{aligned}
\end{equation}
Since $v^{(l)}$, $l=0,1,2$, satisfy \eqref{bi-wave}, 
using Theorem~\ref{Main-thm2}, from the above identity we deduce that
$$
\partial_zA^{(j)}_{i_1\dots i_j}(-,0)=\partial_z \widetilde{A}^{(j)}_{i_1\dots i_j}(-,0), \quad \text{for }i_j\in\{0,1,\dots,n\}, \text{ for }j=0,1,2,3.
$$
This establishes the base case of the induction. Suppose now that \eqref{induction} holds for $k\leq m-2$. We show that it also holds for $k=(m-2)+1$. To this end, we employ the method of higher-order linearization of the input-output map. Since the computations are similar to those in \cite[Section~5]{BKSU2023}, we omit the details. 

We begin with applying $\partial_{\epsilon_1}\cdots \partial_{\epsilon_m}|_{\epsilon=0}$ on the following IBVP
\begin{equation}\label{IBVP_lin_m}
    \left\{
        \begin{aligned}
             \mathcal{L}_{A}u(-,\epsilon) &= 0,&& \text{in } Q,\\\partial_t^\alpha u(-,\epsilon)\big|_{t=0}&= \sum_{i=1}^{m}\epsilon_i \psi_{(\alpha)}^i,&& \text{in } \Omega\times\{0\},\quad \alpha=0,1,2,3,\\(u(-,\epsilon),\Box_{c_2}u(-,\epsilon))&= \left(\sum_{i=1}^{m}\epsilon_i f_i,\,\sum_{i=1}^{m}\epsilon_i g_i\right),&& \text{on } \Sigma.
       \end{aligned}
    \right.
\end{equation}
Now 
\[
\begin{aligned}
&\partial^m_{\epsilon_1\cdots\epsilon_m}\big(\mathcal{L}_A u(-,\epsilon)\big)|_{\epsilon=0}\\
&=\Box_{c_1}\circ\Box_{c_2}(\partial^m_{\epsilon_1\cdots\epsilon_m}u(-,\epsilon))|_{\epsilon=0}\\
    &\quad +\partial^m_{\epsilon_1\cdots\epsilon_m}
    \left\{\sum_{j=0}^{3}\sum_{i_1,\dots,i_j=0}^{n}
    \left(
    \sum_{k\in \mathbb{N}}    \partial_z^k A_{i_1\dots i_j}^{(j)}(-,0)
    \frac{\{u(-,\epsilon)\}^{k}}{k!}
    \right)
    D_{i_1\dots i_j}^{j}u(-,\epsilon)
    \right\}\Big|_{\epsilon=0}.
\end{aligned}
\]
We observe the following properties of the second term above:
\begin{itemize}
\item The terms corresponding to $k\geq m$, that is
$$        \partial^m_{\epsilon_1\cdots\epsilon_m}\left\{\sum_{j=0}^{3}\sum_{i_1,\dots,i_j=0}^{n}
    \left(
    \sum_{k=m}^{\infty}
    \partial_z^k A_{i_1\dots i_j}^{(j)}(-,0)
    \frac{\{u(-,\epsilon)\}^{k}}{k!}
    \right)
    D_{i_1\dots i_j}^{j}u(-,\epsilon)
    \right\},
   $$
   vanish upon evaluation at $\epsilon=0$, since at least one factor of $u(-,\epsilon)$ remains, and $u(-,0)=0$.\vspace{3mm}
\item The term corresponding to $k=m-1$ may contribute for each $j=0,1,2,3$. For $j=0$, we obtain
$$
\begin{aligned}
&\partial^m_{\epsilon_1\cdots\epsilon_m}
\left(
\partial_z^{m-1}A^{(0)}(-,0)
\frac{\{u(-,\epsilon)\}^{m}}{(m-1)!}
\right)\Big|_{\epsilon=0}\\
&\quad =\,
m\,\partial_z^{m-1}A^{(0)}(-,0)
v^{(1)}\cdots v^{(m)}, \quad \text{where }v^{(k)}=\partial_{\epsilon_k}u(-,\epsilon)|_{\epsilon=0}.
\end{aligned}
$$
For $j=1,2,3$, and $i_1,\dots,i_j\in\{0,1,\dots,n\}$, we similarly obtain
$$
\begin{aligned}
&\left.
\partial_{\epsilon_1}\cdots\partial_{\epsilon_m}
\left(
\partial_z^{m-1}A_{i_1\dots i_j}^{(j)}(-,0)
\frac{\{u(-,\epsilon)\}^{m-1}}{(m-1)!}
D_{i_1\dots i_j}^{j}u(-,\epsilon)
\right)\right|_{\epsilon=0}\\
&\quad =
\partial_z^{m-1}A_{i_1\dots i_j}^{(j)}(-,0)
\sum_{k=1}^{m}
D_{i_1\dots i_j}^{j}v^{(k)}
\prod_{\substack{l=1\\l\neq k}}^{m}v^{(l)}.
\end{aligned}
$$

\item We denote the remaining terms by $H_m$, defined as
$$
\begin{aligned}
H_m
:=
\partial^m_{\epsilon_1\cdots\epsilon_m}
\left\{
\sum_{j=0}^{3}\sum_{i_1,\dots,i_j=0}^{n}
\left(
\sum_{k=0}^{m-2}
\partial_z^k A_{i_1\dots i_j}^{(j)}(-,0)
\frac{\{u(-,\epsilon)\}^{k}}{k!}
\right)
D_{i_1\dots i_j}^{j}u(-,\epsilon)
\right\}\Big|_{\epsilon=0}.
\end{aligned}
$$
For the operator $\mathcal{L}_{\widetilde A}$, the corresponding term
$$
\begin{aligned}
\left.
\partial_{\epsilon_1}\cdots\partial_{\epsilon_m}
\left\{
\sum_{j=0}^{3}\sum_{i_1,\dots,i_j=0}^{n}
\left(
\sum_{k=0}^{m-2}
\partial_z^k \widetilde{A}_{i_1\dots i_j}^{(j)}(-,0)
\frac{\{\widetilde{u}(-,\epsilon)\}^{k}}{k!}
\right)
D_{i_1\dots i_j}^{j}\widetilde{u}(-,\epsilon)
\right\}
\right|_{\epsilon=0}
\end{aligned}
$$
also coincides with $H_m$. This follows from the induction assumption $\partial_z^kA^{(j)}=\partial_z^k\widetilde{A}^{(j)}$ for $0\leq k \leq m-2$, see \cite[p.~27]{BKSU2023} for a similar argument.
\end{itemize}
Therefore, applying $\partial_{\epsilon_1}\cdots \partial_{\epsilon_m}|_{\epsilon=0}$, and denoting $w^{(m)} := \partial_{\epsilon_1}\cdots \partial_{\epsilon_m} u|_{\epsilon=0}$, \eqref{IBVP_lin_m} becomes
\begin{equation}\label{IBVP_w_m}
    \left\{
    \begin{aligned}
        &\Box_{c_1}\circ \Box_{c_2}w^{(m)}+H_m\\&
        +\sum_{j=0}^{3}\sum_{i_1,\dots,i_j=0}^{n}
        \partial_z^{m-1}A_{i_1\dots i_j}^{(j)}(-,0)
        \times\sum_{k=1}^{m}D_{i_1\dots i_j}^{j}v^{(k)}
        \prod_{\substack{l=1\\l\neq k}}^{m}v^{(l)}=0,
        \text{in } Q,\\
        &\partial_t^{\alpha}w^{(m)}|_{t=0}=0,
       \text{in }\Omega,\ \text{for }\alpha=0,1,2,3,\\
        &(w^{(m)},\Box_{c_2}w^{(m)})|_{\Sigma}=(0,0).
    \end{aligned}
    \right.
\end{equation}
Similarly, for the operator $\mathcal{L}_{\widetilde{A}}$, we get
\begin{equation}\label{IBVP_w_m_tilde}
    \left\{
    \begin{aligned}
        &\Box_{c_1}\circ \Box_{c_2}\widetilde{w}^{(m)}+H_m\\&+\sum_{j=0}^{3}\sum_{i_1,\dots,i_j=0}^{n}\partial_z^{m-1}\widetilde{A}_{i_1\dots i_j}^{(j)}(-,0)\sum_{k=1}^{m}D_{i_1\dots i_j}^{j}v^{(k)}\prod_{\substack{l=1\\l\neq k}}^{m}v^{(l)}=0, \text{ in } Q,\\
&\partial_t^{\alpha}\widetilde{w}^{(m)}|_{t=0}=0,\text{ in }\Omega, \, \text{ for }\alpha=0,1,2,3,\\
        &(\widetilde{w}^{(m)},\Box_{c_2}\widetilde{w}^{(m)})|_{\Sigma}=(0,0).
    \end{aligned}
    \right.
\end{equation}
Proceeding as in the second-order linearization, we subtract \eqref{IBVP_w_m_tilde} from \eqref{IBVP_w_m}, multiply the resulting equation by a solution $v^{(0)}$ of \eqref{bi-wave} and integrate over $Q$. Using integration by parts, the initial and boundary
conditions, and the fact that
$\Lambda_A=\Lambda_{\widetilde A}$ on $U_\delta$, we obtain
\[
\int_Q
(\Box_{c_1}\circ\Box_{c_2})
\big(w^{(m)}-\widetilde{w}^{(m)}\big)
v^{(0)}\,\mathrm{d}t\,\mathrm{d}x=0.
\]
We therefore obtain the integral identity
$$
\sum_{j=0}^{3}\sum_{i_1,\dots,i_j=0}^{n}\int_Q\partial_z^{m-1}\Big(A_{i_1\dots i_j}^{(j)}(-,0)-\widetilde{A}_{i_1\dots i_j}^{(j)}(-,0)\Big)v^{(0)}\sum_{k=1}^{m}D_{i_1\dots i_j}^{j}v^{(k)}\prod_{\substack{l=1\\l\neq k}}^{m}v^{(l)} \mathrm{d}t \, \mathrm{d}x=0,
$$
where $v^{(l)}$ satisfies \eqref{bi-wave} for $l=0,1,\dots,m$. Choosing $v^{(l)}=1$ for $l=3,\dots,m$, the integral identity becomes
$$
\sum_{j=0}^{3}\sum_{i_1,\dots,i_j=0}^{n}\int_Q F^{(j)} v^{(0)}[v^{(1)}D^j_{i_1\dots,i_j}v^{(2)}+v^{(2)}D^j_{i_1\dots,i_j}v^{(1)}]\mathrm{d}t \, \mathrm{d}x=0,
$$
where 
\[
F^{(j)}=
\begin{cases}
\displaystyle\frac{m}{2}\partial_z^{m-1}
(A^{(0)}-\widetilde A^{(0)})(\cdot,0), & j=0,\\[2mm]
\partial_z^{m-1}
(A^{(j)}-\widetilde A^{(j)})(\cdot,0), & j=1,2,3.
\end{cases}
\]
Applying Theorem~\ref{Main-thm2} we obtain 
$$
\partial_z^{m-1}A_{i_1\dots i_j}^{(j)}((t,x),0)=\partial_z^{m-1}\widetilde{A}_{i_1\dots i_j}^{(j)}((t,x),0), \quad \forall (t,x) \in Q,
$$
for $i_l\in \{0,1,\dots,n\},\,j=0,1,2,3$,  and  $l=1,\cdots,j$.
Thus, by the method of mathematical induction, we conclude the proof of Theorem~\ref{Main-thm1}.

\section*{Acknowledgments}
PK is supported by Postdoctoral Fellowship at the Yau Mathematical Sciences Center, Tsinghua University. He is grateful to Dr. Suman Kumar Sahoo for helpful discussions and suggesting the reference \cite{Isakov_biwave}. TM acknowledges UGC for the PhD research fellowship. The authors thank the Department of Mathematics, Indian Institute of Science Education and Research Bhopal, India, for their continuous support throughout this research.

\bibliographystyle{alpha}
\bibliography{reference}

\end{document}